\documentclass[11pt, twoside]{article}

\newcommand\version{December 14, 2026}

\usepackage[english]{babel}

\usepackage{amssymb}
\usepackage{mathrsfs}
\usepackage{amsmath}
\usepackage{amsthm}
\usepackage{amsfonts}
\usepackage{latexsym}
\usepackage{indentfirst}
\usepackage{color}
\usepackage{txfonts}
\usepackage{enumerate}

\usepackage[colorlinks=true,
linkcolor=blue,
citecolor=red,
urlcolor=magenta,
backref=page
]{hyperref}

\usepackage{anysize}

\allowdisplaybreaks

\newtheorem{theorem}{Theorem}[section]
\newtheorem{lemma}[theorem]{Lemma}
\newtheorem{corollary}[theorem]{Corollary}
\newtheorem{proposition}[theorem]{Proposition}

\theoremstyle{definition}
\newtheorem{remark}[theorem]{Remark}

\newtheorem{definition}[theorem]{Definition}
\newcounter{assum}

\renewcommand{\appendix}{\par
\setcounter{section}{0}
\setcounter{subsection}{0}
\setcounter{subsubsection}{0}
\gdef\thesection{\@Alph\c@section}
\gdef\thesubsection{\@Alph\c@section.\@arabic\c@subsection}
\gdef\theHsection{\@Alph\c@section.}
\gdef\theHsubsection{\@Alph\c@section.\@arabic\c@subsection}
\csname appendixmore\endcsname
}

\numberwithin{equation}{section}

\begin{document}
\title{\bf\Large
A Sharp Fractional Perimeter Inequality and a Comparison of Isoperimetric Deficits\footnotetext{\hspace{-0.35cm} 2020 {\it
Mathematics Subject Classification}.
Primary 49Q20; Secondary 46E35, 28A75, 52A40.
\endgraf {\it Key words and phrases.}
fractional perimeter, sharp isoperimetric inequality, set of finite perimeter,
quantitative isoperimetric inequality, fractional Sobolev inequality.
\endgraf R.L.F. acknowledges partial support through the German Research
Foundation grants EXC-2111-390814868, TRR 352--Project-ID 470903074 and from OpenAI through the ChatGPT for Academic Researchers program.
P.I. acknowledges partial support from the US NSF CAREER grant
DMS-2152401, US NSF grant DMS-2554183, a Simons Fellowship,
and a Humboldt Research Fellowship for Experienced Researchers.
This project is partially supported by the National Natural
Science Foundation of China (Grant Nos. 12431006, 12371093, 12501118, and 12601167),
the Beijing Natural Science Foundation (Grant No. 1262011), the
Natural Science Foundation of Fujian Province (Grant No. 2026J008197),
the Fundamental Research Funds for the Central Universities
(Grant No. 2253200028), and Longyuan Young Talents of Gansu Province.}}
\author{Rupert L. Frank, Paata Ivanisvili, Xiaosheng Lin,  Dachun Yang, \\
Sibei Yang, Wen Yuan and Yangyang Zhang}
\date{\version}
\maketitle

\vspace{-0.7cm}

\begin{center}
\begin{minipage}{13cm}
{\small {\bf Abstract.}\quad
Let $n\geq 2$ and $s\in (0,1)$. We prove that, among sets of finite
volume in $\mathbb R^n$ with a given positive finite classical
perimeter, balls uniquely maximize the fractional $s$-perimeter,
up to sets of measure zero. This answers a question of Maz'ya.
We deduce this result from a stronger comparison of the classical
and fractional isoperimetric deficits.
The proof relies on a pairing of the endpoints of one-dimensional
sections at different scales and a comparison with the distribution
of chord lengths in a ball. We also obtain a quantitative stability
estimate in terms of the Fraenkel asymmetry.}
\end{minipage}
\end{center}

\vspace{0.1cm}

\tableofcontents
\section{Introduction}\label{sec:intro}

The well-known isoperimetric inequality and its fractional counterpart state that, among sets of given volume, balls minimize both the classical perimeter and the fractional perimeter. In this paper, we prove that among sets of finite volume and given classical perimeter, balls \emph{maximize} the fractional
perimeter.

Throughout this paper, we assume that $n\geq2$ and $s\in (0,1)$. For a measurable set $E\subset\mathbb R^n$, we write
$$
P(E):=|D\mathbf1_E|(\mathbb R^n)
\quad\text{and}\quad
P_s(E):=\int_E\int_{\mathbb R^n\setminus E}
\frac{dy\,dx}{|x-y|^{n+s}}
$$
for its distributional perimeter and its fractional $s$-perimeter,
respectively. Maz'ya \cite[Problem 1, p.\,5]{m18} asked for the best
constant $C$ in the inequality
\begin{align}\label{eq:mazya}
P_s(\Omega)\leq C
\left[\mathcal H^{n-1}(\partial\Omega)\right]^{\frac{n-s}{n-1}}
\end{align}
for bounded smooth domains $\Omega\subset\mathbb R^n$, where $\mathcal H^{n-1}$ denotes $(n-1)$-dimensional Hausdorff measure. Since $\mathcal H^{n-1}(\partial\Omega)=P(\Omega)$ for bounded smooth
domains, the natural problem for sets of finite perimeter is to maximize
$$
\frac{P_s(E)}{[P(E)]^p},
$$
where we have put $p:=(n-s)/(n-1)$. 

The planar case of Maz'ya's problem was settled independently by the first two authors
\cite[Theorem 1.1]{fi26} for sets of finite perimeter and by the last
five authors \cite[Theorem 1.1]{lyyyz26} for bounded $C^1$ domains.
Fan, Li and Zhang \cite[Theorem 1.1]{flz26} proved it in dimension
three. 

The following theorem, which is our main result, settles the problem in all dimensions.

\begin{theorem}\label{thm:main}
Let $s\in (0,1)$ and $p:=\frac{n-s}{n-1}$.
Then, for any measurable set $E\subset\mathbb R^n$ with
$|E|\in (0,\infty)$ and $P(E)<\infty$,
\begin{align}\label{eq:main}
P_s(E)\leq C_{n,s}[P(E)]^p,
\end{align}
where
\begin{align}\label{eq:constant}
C_{n,s}
=\frac{P_s(B_1)}{[P(B_1)]^p}
=\left(\frac{2^{n-1}}{n\omega_n}\right)^{\frac{1-s}{n-1}}
\frac{\pi^{\frac{n-1}{2}}\Gamma\left(\frac{3-s}{2}\right)}
{s(1-s)\Gamma\left(\frac{n+2-s}{2}\right)}.
\end{align}
Moreover, equality holds if and only if $E$ agrees
almost everywhere with a ball.
\end{theorem}

In particular, $C_{n,s}$ is the best constant in Maz'ya's inequality
\eqref{eq:mazya}.

We will derive Theorem \ref{thm:main} from a stronger result, which we will present now. It is conveniently stated in terms of the deficits 
\begin{align*}
	\delta(E):=\frac{P(E)}{P(E^\ast)}-1
	\quad\text{and}\quad
	\delta_s(E):=\frac{P_s(E)}{P_s(E^\ast)}-1,
\end{align*}
where $E^\ast$ denotes the open ball centered at the origin with
$|E^\ast|=|E|$. By the classical and fractional
isoperimetric inequalities (see De Giorgi \cite{d58} and Frank and
Seiringer \cite[(4.2)]{fs08}), both $\delta(E)$ and $\delta_s(E)$ are nonnegative and each vanishes precisely when $E$ agrees almost everywhere with a ball.

\begin{theorem}\label{thm:deficit}
Let $s\in (0,1)$ and $p:=\frac{n-s}{n-1}$.
Then, for any measurable set $E\subset\mathbb R^n$ with
$|E|\in (0,\infty)$ and $P(E)<\infty$,
\begin{align}\label{eq:deficit}
\delta_s(E)
\leq\left[1+\frac{c_{n,s}}{s}\delta(E)\right]^s-1
\leq c_{n,s}\delta(E),
\end{align}
where
\begin{align}\label{eq:coefficient}
c_{n,s}:=p-\frac{[P(B_1)]^2}{2^s s(n-1)P_s(B_1)}\in (s,1).
\end{align}
Moreover, equality in either inequality in \eqref{eq:deficit} holds if and only
if $E$ agrees almost everywhere with a ball.
\end{theorem}

The thrust of the theorem is the left inequality in \eqref{eq:deficit}. The right inequality follows immediately from the elementary inequality $(1+t)^s \leq 1 + s t$. 

For the proof of Theorem \ref{thm:main}, however, the weaker inequality $\delta_s(E) \leq c_{n,s}\delta(E)$, which is a consequence of \eqref{eq:deficit}, together with the trivial bound $c_{n,s}\leq p$ suffices; see the proof in the next section. In passing, we mention that the bound $\delta_s(E)\leq C\delta(E)$ for some $C$ depending on $n$ and $s$ was already shown by Di Castro et al.\ \cite[Theorem 1.3 and (1.7)--(1.8)]{dnrv15}. The new point is that the constant can be taken strictly smaller than $p$.

We believe that the left inequality in \eqref{eq:deficit} is interesting in its own right. It shows that $\delta_s(E)$ can grow at most like $\delta(E)^s$ for large $\delta(E)$. Considering $E$ to be the union of $N$ balls of the same radius whose mutual distances tend to infinity, we see that $1+\delta(E) = N^{1/n}$, while $1+\delta_s(E) \to N^{s/n}$. This shows that our growth bound on $\delta_s(E)$ is of the optimal order.

The linear inequality $\delta_s(E)\leq c_{n,s}\delta(E)$,
together with the bound $c_{n,s}<1$ and the quantitative
isoperimetric inequality of Fusco, Maggi and Pratelli
\cite{fmp08}, also yields a quantitative stability estimate
for the inequality in Theorem \ref{thm:main}. We measure the
distance of a set from a ball by the Fraenkel asymmetry
$$
\mathcal A(E):=\inf_{x\in\mathbb R^n}
\frac{|E\triangle(x+E^\ast)|}{|E|}.
$$

\begin{corollary}\label{cor:stability}
Let $s\in (0,1)$ and $p:=\frac{n-s}{n-1}$.
Then there is a constant $\kappa_n\in (0,\infty)$ depending only on $n$
such that, for any measurable set $E\subset\mathbb R^n$ with
$|E|\in (0,\infty)$ and $P(E)<\infty$,
\begin{align}\label{eq:stability}
1-\frac{P_s(E)}{C_{n,s}[P(E)]^p}
\geq \frac{n-1}{n}(p-c_{n,s})\frac{\delta(E)}{1+\delta(E)}
\geq\kappa_n(1-s)\mathcal A(E)^2.
\end{align}
\end{corollary}

Finally, we mention a consequence of Theorem \ref{thm:main} for a fractional Sobolev inequality. By Maz'ya's characterization \cite[Theorem 6.2 and Example 6.4]{m03} (with $q=p$ and $\alpha=s/p$ in his notation), \eqref{eq:mazya} holds for all such domains if and
only if the fractional Sobolev inequality
\begin{align}\label{eq:function}
	\left[\int_{\mathbb R^n}\int_{\mathbb R^n}
	\frac{|f(x)-f(y)|^p}{|x-y|^{n+s}}\,dy\,dx\right]^{\frac{1}{p}}
	\leq (2C)^{\frac{1}{p}}\|\nabla f\|_{L^1(\mathbb R^n)}
\end{align}
holds for every real-valued $f\in C_{\mathrm c}^\infty(\mathbb R^n)$. Since we have seen that $C_{n,s}$, given by \eqref{eq:constant}, is the optimal constant in \eqref{eq:mazya}, we see that $(2C_{n,s})^{1/p}$ is the best constant in the fractional Sobolev inequality \eqref{eq:function}. For the planar case, see \cite[Remark 1.2]{lyyyz26}.

\medskip

The remainder of this article is organized as follows.

We begin Section \ref{sec:proof} by stating Theorem \ref{thm:normalized},
which gives a family of inequalities comparing the classical and
fractional isoperimetric deficits. We then show how the main results
of Section \ref{sec:intro} follow from this theorem.

In Subsection \ref{sec:sections}, we slice a polyhedral set along
parallel lines. By pairing the endpoints of each section, we construct
a one-dimensional distribution and use it to estimate the fractional
perimeter. In Subsection \ref{sec:classical}, we estimate this
distribution in terms of the boundary of the set. In Subsection
\ref{sec:one}, we prove a one-dimensional inequality that compares
this distribution with that of the unit ball. Finally, in Subsection
\ref{sec:average}, we combine these estimates and integrate over all
directions to prove Theorem \ref{thm:normalized} for polyhedral sets.
We complete the proof by approximation.

Let us specify our notation. We write $B_1$ for the open unit ball in $\mathbb R^n$ centered at the
origin, $\omega_j$ for the volume of the unit ball in $\mathbb R^j$,
$\mathbb S^{n-1}$ for the unit sphere in $\mathbb R^n$, and
$u^\perp:=\{z\in\mathbb R^n: z\cdot u=0\}$ for $u\in\mathbb S^{n-1}$.
For a measurable set $F$, $|F|$ denotes its Lebesgue measure in the
relevant dimension; for subsets of $u^\perp$ this is
$(n-1)$-dimensional measure.


\section{Proofs of Main Results}\label{sec:proof}

The key to deriving the results presented in the previous section is the following comparison between the classical and fractional isoperimetric deficits.

\begin{theorem}\label{thm:normalized}
Let $s\in (0,1)$. Then there is a constant $\alpha_{n,s}\in (0,\infty)$
such that, for any $b\in [1,\infty)$ and any measurable set
$E\subset\mathbb R^n$ with $|E|\in (0,\infty)$ and $P(E)<\infty$,
\begin{align}\label{eq:family}
b^{1-s}[1+\delta_s(E)]+\alpha_{n,s}(\sqrt b-1)^2
\leq s+c_{n,s}\delta(E)+(1-s)b,
\end{align}
where $c_{n,s}$ is given by \eqref{eq:coefficient}.
\end{theorem}

Taking $b=1$ gives the bound $\delta_s(E) \leq c_{n,s}\delta(E)$ in \eqref{eq:deficit}. As we have already mentioned, and as we will see soon, this is enough to deduce Theorem \ref{thm:main} and Corollary \ref{cor:stability}.

Before proving Theorem \ref{thm:normalized}, let us use it to deduce the results of Section \ref{sec:intro}.

\begin{proof}[Proof of Theorem \ref{thm:deficit}]
	If $\delta(E)=0$, then $E$ agrees almost everywhere with a ball
	by the classical isoperimetric inequality \cite{d58}, and equality holds
	throughout \eqref{eq:deficit}. Suppose now that $\delta(E)>0$.
	Strict concavity of $t\mapsto t^s$ gives strictness in the second
	inequality in \eqref{eq:deficit}. Since the middle term is positive,
	the first inequality is strict if $\delta_s(E)\leq0$. We may therefore
	assume that $\delta_s(E)>0$. Taking
	$$
	b=(1+\delta_s(E))^{1/s}
	$$
	in \eqref{eq:family}, we obtain
	\begin{align}\label{eq:nonlinear-remainder}
	s\big[(1+\delta_s(E))^{1/s}-1\big]
	+\alpha_{n,s}\big[(1+\delta_s(E))^{1/(2s)}-1\big]^2
	\le c_{n,s}\delta(E).
	\end{align}
	Since $\alpha_{n,s}>0$ and $\delta_s(E)>0$, the left
	inequality in \eqref{eq:deficit} is strict.
	
	The bounds $s<c_{n,s}<1$ in \eqref{eq:coefficient} will be
	established in Remark \ref{rem:constants} below.
\end{proof}

\begin{proof}[Proof of Theorem \ref{thm:main}]
Since $E^\ast$ is a dilate of $B_1$ and $(n-1)p=n-s$, we have
$$
\frac{P_s(E)}{C_{n,s}[P(E)]^p}
=\frac{P_s(E)}{P_s(E^\ast)}
\left[\frac{P(E^\ast)}{P(E)}\right]^p
=\frac{1+\delta_s(E)}{[1+\delta(E)]^p}.
$$
Since $c_{n,s}<p$ by \eqref{eq:coefficient}, Theorem \ref{thm:deficit}
and Bernoulli's inequality give
$$
1+\delta_s(E)
\leq 1+c_{n,s}\delta(E)
\leq 1+p\,\delta(E)
\leq [1+\delta(E)]^p.
$$
This proves \eqref{eq:main}. Bernoulli's inequality is strict if
$\delta(E)>0$. By De Giorgi's theorem \cite{d58}, if $\delta(E)=0$, then $E$ agrees almost everywhere with a ball and equality holds throughout.

The explicit formula for $C_{n,s}$ in \eqref{eq:constant}
will be derived in Remark \ref{rem:constants} below.
\end{proof}

\begin{proof}[Proof of Corollary \ref{cor:stability}]
The estimates in the proof of Theorem \ref{thm:main} give
\begin{align*}
1-\frac{P_s(E)}{C_{n,s}[P(E)]^p}
&=1-\frac{1+\delta_s(E)}{[1+\delta(E)]^p}\notag\\
&\geq1-\frac{1+c_{n,s}\delta(E)}{1+p\delta(E)}
=\frac{(p-c_{n,s})\delta(E)}{1+p\delta(E)}.
\end{align*}
Since $p\leq n/(n-1)$ and $c_{n,s}<1$, we have
\begin{align*}
	\frac{(p-c_{n,s})\delta(E)}{1+p\delta(E)}
	&\geq\frac{n-1}{n}(p-c_{n,s})
	\frac{\delta(E)}{1+\delta(E)}\\
	&\geq\frac{1-s}{n}\frac{\delta(E)}{1+\delta(E)}.
\end{align*}
By the quantitative isoperimetric inequality of Fusco, Maggi and
Pratelli \cite[Theorem 1.1]{fmp08}, there is a constant
$b_n\in (0,\infty)$ depending only on $n$ such that
$\delta(E)\geq b_n\mathcal A(E)^2$. Since $\mathcal A(E)\leq2$,
we obtain
$$
\frac{\delta(E)}{1+\delta(E)}
\geq\frac{b_n\mathcal A(E)^2}{1+b_n\mathcal A(E)^2}
\geq\frac{b_n}{1+4b_n}\mathcal A(E)^2.
$$
This proves \eqref{eq:stability} with
$\kappa_n=b_n/(n(1+4b_n))$.
\end{proof}

It remains to prove Theorem \ref{thm:normalized}. This will be achieved in Subsection~\ref{sec:average}.


\subsection{From Fractional Perimeter to a One-Dimensional Distribution}\label{sec:sections}

Let $s\in (0,1)$ and let $E\subset\mathbb R^n$ be a measurable set of
finite measure. We choose a Borel representative of $E$.
For each $x\in E$, write $y=x-hu$ in the definition of $P_s(E)$,
where $h\in (0,\infty)$ and $u\in\mathbb S^{n-1}$. Polar coordinates and Tonelli's theorem give
\begin{align}\label{eq:polar}
P_s(E)=\int_{\mathbb S^{n-1}}J_u(E)\,d\sigma(u),\qquad
J_u(E):=\int_0^\infty\frac{|E\setminus(E+hu)|}{h^{1+s}}\,dh,
\end{align}
where $d\sigma$ denotes surface measure on $\mathbb S^{n-1}$.
The function $u\mapsto J_u(E)$ is measurable, since
$2|E\setminus(E+hu)|=\|\mathbf1_E-\mathbf1_E(\cdot-hu)\|_{L^1(\mathbb R^n)}$
is continuous in $(h,u)$.
Fix $u\in\mathbb S^{n-1}$. We compute $J_u(E)$ by slicing $E$ along
lines parallel to $u$. For $x\in u^\perp$, the section of $E$ on the
line through $x$ is
$$
E_{u,x}:=\{v\in\mathbb R:x+vu\in E\}.
$$
On the same line, the section of $E+hu$ is $E_{u,x}+h$.
For a measurable set $F\subset\mathbb R$ and $h\in [0,\infty)$, let
$$
\eta_F(h):=|F\setminus(F+h)|,
$$
which equals $\frac12\int_{\mathbb R}|\mathbf1_F(v)-\mathbf1_F(v-h)|\,dv$
when $|F|<\infty$.
Thus $\eta_F(h)$ measures how much of $F$ is left uncovered when we
shift it to the right by $h$. Integrating over the lines parallel
to $u$ and applying Tonelli's theorem, we obtain
\begin{align}\label{eq:direction}
	J_u(E)=\int_{u^\perp}\int_0^\infty
	\frac{\eta_{E_{u,x}}(h)}{h^{1+s}}\,dh\,dx.
\end{align}
For bounded open sets in the plane, this formula appears in
\cite[(2.8)]{lyyyz26}.

\subsubsection*{Definitions and computations for the ball}

If $F$ is a bounded interval of length $\ell$, then $\eta_F(h)=\min\{h,\ell\}$ and we note that
$$
\int_0^\infty\frac{\min\{h,\ell\}}{h^{1+s}}\,dh
=\frac{\ell^{1-s}}{s(1-s)}.
$$
For the unit ball, every nonempty section is an interval. We can
therefore compute $J_u(B_1)$ from the lengths of its chords.
For the remainder of this section, we write
$$
R(t):=\sqrt{1-t^2},\qquad t\in[0,1].
$$
The section $(B_1)_{u,x}$ is $(-R(|x|),R(|x|))$ for $|x|<1$ and
is empty otherwise. For $t\in [0,1)$, the chord is longer than $2t$
exactly when $|x|<R(t)$. No chord is longer than $2$. Thus the
fraction of the projection of $B_1$ onto $u^\perp$ corresponding to
chords longer than $2t$ is
\begin{align}\label{eq:N-ball}
N_{B_1}(t):=\frac{1}{\omega_{n-1}}
\big|\{x\in u^\perp: |(B_1)_{u,x}|>2t\}\big|
=(1-t^2)_+^{(n-1)/2},\qquad t\in [0,\infty).
\end{align}
We note that this function is independent of $u$.

We define the quantities
\begin{align}\label{eq:averages}
	M:=\frac{1}{\omega_{n-1}}\int_{|x|<1}R(|x|)\,dx
	=\frac{\omega_n}{2\omega_{n-1}},\qquad
	H:=\frac{1}{\omega_{n-1}}\int_{|x|<1}R(|x|)^{1-s}\,dx,
\end{align}
where both integrals are over the unit ball in $\mathbb R^{n-1}$.
Here $M$ depends only on $n$, whereas $H$ depends on $n$ and $s$.
The formula for $M$ follows by slicing $B_1$ into chords of length
$2R(|x|)$.

We can read both averages in \eqref{eq:averages} from $N_{B_1}$.
Indeed, integrating $1$ and $(1-s)t^{-s}$ from $0$ to $R(|x|)$
gives $R(|x|)$ and $R(|x|)^{1-s}$, respectively.
For a nonnegative measurable function $N$ on $[0,\infty)$, write
$$
M_s(N):=\int_0^\infty (1-s)t^{-s}N(t)\,dt.
$$
Integrating first in $x$ instead of $t$, we obtain
\begin{align}\label{eq:moments}
M=\int_0^\infty N_{B_1}(t)\,dt=\int_0^1 R(t)^{n-1}\,dt
\end{align}
and
\begin{align}\label{eq:momentH}
H=M_s(N_{B_1})=\int_0^1 (1-s)t^{-s}R(t)^{n-1}\,dt.
\end{align}
We now apply the interval formula with $\ell=2R(|x|)$ in
\eqref{eq:direction}. By \eqref{eq:averages} and \eqref{eq:momentH},
\begin{align}\label{eq:ball}
J_u(B_1)=\frac{2^{1-s}}{s(1-s)}\int_{\{x\in u^\perp:\,|x|<1\}}
R(|x|)^{1-s}\,dx
=\frac{2^{1-s}\omega_{n-1}}{s(1-s)}M_s(N_{B_1}).
\end{align}

\begin{remark}[On the constants $C_{n,s}$ and $c_{n,s}$]
	\label{rem:constants}
	We are now in a position to complete the computations deferred
	in the proofs of Theorems \ref{thm:main} and \ref{thm:deficit}.
	
	Integrating \eqref{eq:ball} over $\mathbb S^{n-1}$ and using
	\eqref{eq:polar} and \eqref{eq:momentH}, we obtain
	\begin{align}\label{eq:Ps-ball}
		P_s(B_1)=\frac{2^{1-s}n\omega_n\omega_{n-1}H}{s(1-s)}.
	\end{align}
	Moreover, polar coordinates and the beta integral give
	$$
	\omega_{n-1}H
	=\int_{|x|<1}(1-|x|^2)^{\frac{1-s}{2}}\,dx
	=\frac{\pi^{\frac{n-1}{2}}\Gamma\left(\frac{3-s}{2}\right)}
	{\Gamma\left(\frac{n+2-s}{2}\right)}.
	$$
	Together with $P(B_1)=n\omega_n$, this proves the explicit
	formula for $C_{n,s}$ in \eqref{eq:constant}.
	
	Next, substituting \eqref{eq:Ps-ball} into \eqref{eq:coefficient}
	and using \eqref{eq:averages}, we obtain
	\begin{align}\label{eq:c-moments}
		c_{n,s}
		=p-\frac{n(1-s)}{n-1}\frac{M}{H}
		=s+\frac{n(1-s)}{n-1}\left(1-\frac{M}{H}\right).
	\end{align}
	Since $1-t<R(t)<R(t)^{1-s}<1$ for $t\in(0,1)$, we have
	$$
	\frac1n
	=\frac{1}{\omega_{n-1}}\int_{|x|<1}(1-|x|)\,dx
	<M<H<1.
	$$
	In particular, $1/n<M/H<1$, which by \eqref{eq:c-moments}
	implies $s<c_{n,s}<1$.
\end{remark}

\subsubsection*{Bounded polyhedral sets}

We now turn to bounded open sets with polyhedral boundary
in the sense of \cite[Remark~9.5]{m12}, which we shall simply
call \emph{bounded polyhedral sets}. Thus, near each boundary point,
after a suitable rotation of coordinates, $E$ is the epigraph
of a Lipschitz, finitely piecewise affine function. We call a direction $u\in\mathbb S^{n-1}$ \emph{regular} for $E$
if every line parallel to $u$ meets $\partial E$ in only finitely
many points.
A section of $E$ may consist of several disjoint intervals, so its
total length alone need not determine $\eta_{E_{u,x}}(h)$.
The following proposition shows that replacing $N_{B_1}$ in
\eqref{eq:ball} by a suitable function $N_u$ gives an upper bound
for $J_u(E)$.

\begin{proposition}\label{prop:moment}
Let $s\in (0,1)$ and let $E\subset\mathbb R^n$ be a bounded polyhedral set
of positive measure. Then, for any $u\in\mathbb S^{n-1}$ regular for $E$,
there is a bounded, nonnegative, nonincreasing, right-continuous
function $N_u$ on $[0,\infty)$ with compact support such that
\begin{align}\label{eq:mass}
\int_0^\infty N_u(z)\,dz=\frac{|E|}{2\omega_{n-1}}
\end{align}
and
\begin{align}\label{eq:moment}
\frac{J_u(E)}{J_u(B_1)}\leq\frac{M_s(N_u)}{H}.
\end{align}
For $E=B_1$ the same conclusions hold for every $u\in\mathbb S^{n-1}$ with the choice
$N_u=N_{B_1}$, and equality holds in \eqref{eq:moment}.
\end{proposition}

The proof of this proposition will be given at the end of this subsection.

Let us explain how Proposition \ref{prop:moment} enters the proof
of Theorem \ref{thm:normalized}. Since both deficits $\delta(E)$ and $\delta_s(E)$ are invariant under dilations, we may assume for this purpose that $|E|=\omega_n$.
Then $E^\ast=B_1$ and, since $J_u(B_1)$ is independent of $u$,
\eqref{eq:polar} gives
\begin{align}\label{eq:avg-delta-s}
	1+\delta_s(E)=\frac{1}{n\omega_n}\int_{\mathbb S^{n-1}}
	\frac{J_u(E)}{J_u(B_1)}\,d\sigma(u).
\end{align}
By \eqref{eq:moment}, the integrand on the right side is bounded above by
$M_s(N_u)/H$ for every regular direction $u$. In the further arguments, it will also be important that, by \eqref{eq:mass} and \eqref{eq:moments}, $N_u$ and $N_{B_1}$
have the same integral $M$.

We now turn to the construction of the function $N_u$ in
Proposition \ref{prop:moment}. This construction will involve
a pairing of the endpoints of each section $E_{u,x}$.
To motivate the choice of pairing, recall that for any
interval $(v,w)\subset\mathbb R$ and any $\tau\geq0$ we have
$$
\frac12\eta_{(v,w)}(2\tau)=\min\left\{\frac{w-v}{2},\tau\right\}.
$$
If a section has several components, one could sum the truncated
half-lengths of the individual components. This sum, however, need
not be continuous when a gap closes. For example, let
$F_\varepsilon=(-1,-\varepsilon)\cup(\varepsilon,1)$, $\varepsilon\in (0,1)$.
Although $|F_\varepsilon\triangle(-1,1)|=2\varepsilon$, for $\tau\in (0,1/2)$
we have
$$
\lim_{\varepsilon\to0^+}2\min\left\{\frac{1-\varepsilon}{2},\tau\right\}
=2\tau>\tau=\frac12\eta_{(-1,1)}(2\tau).
$$
On the other hand, pairing the two outer endpoints with each other and the two inner
endpoints with each other gives $\tau+\min\{\varepsilon,\tau\}\to\tau$.
This suggests minimizing over all pairings of the endpoints.

Let us use this idea to introduce a certain quantity $m_\tau(F)$. 
Let $F\subset\mathbb{R}$ be a finite union of bounded intervals.
Then, up to a set of measure zero,
$$
F=\bigcup_{j=1}^k(v_{2j-1},v_{2j}),\qquad
v_1<v_2<\cdots<v_{2k}.
$$
The reduced boundary $\partial^*F=\{v_1,\ldots,v_{2k}\}$ consists
precisely of the jump points of $\mathbf1_F$. In particular, two
intervals separated by a single missing point are merged before
their endpoints are recorded. Let $\mathcal P(F)$ be the set of
all partitions of $\partial^*F$ into $k$ pairs.
We allow $k=0$, in which case the only pairing is empty.
We write $\#A$ for the cardinality of a finite set $A$.
For any $\pi\in\mathcal P(F)$, write each pair as $(v,w)$ with $v<w$.
As $y$ crosses any endpoint, the number of intervals $(v,w)$ in
this pairing that contain $y$ changes by one. Thus
$$
\mathbf1_F(y)\equiv\#\{i:v_i<y\}
\equiv\sum_{(v,w)\in\pi}\mathbf1_{(v,w)}(y)\pmod2
\quad\text{for a.e. }y\in\mathbb R.
$$
Writing this identity at $y$ and $y-2\tau$ gives
\begin{align*}
\eta_F(2\tau)
&=\frac12\int_{\mathbb R}|\mathbf1_F(y)-\mathbf1_F(y-2\tau)|\,dy\\
&\leq\sum_{(v,w)\in\pi}\eta_{(v,w)}(2\tau)
=\sum_{(v,w)\in\pi}\min\{w-v,2\tau\}.
\end{align*}
Minimizing the last sum leads to an instance of the classical
minimum-weight perfect matching problem. For general background on this, we refer, for instance, to \cite[Chapter 11]{kv18}.

\begin{definition}\label{def:minimum}
Let $F\subset\mathbb R$ be a finite union of bounded intervals, possibly
empty. For $\tau\in [0,\infty)$, define
\begin{align}\label{eq:minimum}
m_\tau(F):=\min_{\pi\in\mathcal{P}(F)}
\sum_{(v,w)\in\pi}\rho_\tau(v,w),\qquad
\rho_\tau(v,w):=\min\left\{\frac{|v-w|}{2},\tau\right\}.
\end{align}
In particular, $m_\tau(\emptyset)=0$.
\end{definition}

Let us summarize some properties of $m_\tau(F)$.

\begin{lemma}\label{lem:minimum}
Let $F,G\subset\mathbb R$ be finite unions of bounded intervals.
Then $\tau\mapsto m_\tau(F)$ is nondecreasing, concave, and
piecewise affine on $[0,\infty)$. Moreover, for any $a,\tau\in [0,\infty)$,
\begin{align}\label{eq:etabound}
\eta_F(2\tau)\leq 2m_\tau(F),\qquad
\lim_{\tau\rightarrow\infty}m_\tau(F)=\frac{|F|}{2},
\end{align}
\begin{align}\label{eq:truncate}
\min\{a,m_\tau(F)\}\leq m_{\min\{a,\tau\}}(F),
\end{align}
and
\begin{align}\label{eq:lipschitz}
|m_\tau(F)-m_\tau(G)|\leq \frac{1}{2}|F\triangle G|.
\end{align}
\end{lemma}

\begin{proof}
We expand the minimum in each summand of \eqref{eq:minimum} and obtain
\begin{align}\label{eq:affine}
m_\tau(F)=
\min_{\substack{\pi\in\mathcal P(F)\\ \pi'\subseteq\pi}}
\left\{\frac12\sum_{(v,w)\in\pi'}(w-v)+(k-\#\pi')\tau\right\}.
\end{align}
Each pair in $\pi'$ contributes its half-length, and each pair in
$\pi\setminus\pi'$ contributes $\tau$. As a finite minimum of affine
functions with nonnegative slopes, $m_\tau(F)$ is nondecreasing,
concave and piecewise affine in $\tau$.

The inequality in \eqref{eq:etabound} follows from the calculation
preceding Definition \ref{def:minimum}. Pairing $v_{2j-1}$ with $v_{2j}$
gives the reverse bound for large $\tau$. Indeed, if $k\geq1$, then
$$
|F|=\eta_F(2\tau)\leq2m_\tau(F)
\leq\sum_{j=1}^k(v_{2j}-v_{2j-1})=|F|
\quad\text{for }2\tau\geq v_{2k}-v_1.
$$
For $k=0$ both sides vanish. This proves \eqref{eq:etabound}.

To obtain \eqref{eq:truncate}, we take a
minimizing pairing $\pi$ at scale $\min\{a,\tau\}$. Then
\begin{align*}
\min\{a,m_\tau(F)\}
&\leq\min\left\{a,\sum_{(v,w)\in\pi}\rho_\tau(v,w)\right\}\\
&\leq\sum_{(v,w)\in\pi}\min\{a,\rho_\tau(v,w)\}
=m_{\min\{a,\tau\}}(F).
\end{align*}

For \eqref{eq:lipschitz}, we observe that $\mathbf1_{F\triangle G}$
jumps precisely where exactly one of $\mathbf1_F$ and $\mathbf1_G$
jumps. Thus
$$
\partial^*(F\triangle G)=\partial^*F\triangle\partial^*G.
$$
Take minimizing pairings of $\partial^*F$ and $\partial^*G$
and form a list consisting of all pairs in these two pairings,
including repetitions. Each point of $\partial^*(F\triangle G)$
occurs exactly once in this list, whereas each point of
$\partial^*F\cap\partial^*G$ occurs exactly twice.

Suppose that a point $x$ occurs twice, paired with $y$ and $z$,
respectively. If $y\ne z$, we replace these two pairs by the
single pair consisting of $y$ and $z$. This does not increase
the total cost, since
$$
\rho_\tau(y,z)\leq\rho_\tau(y,x)+\rho_\tau(x,z).
$$
If $y=z$, we simply remove both pairs. Repeating this procedure
until no point occurs twice, we obtain a pairing of
$\partial^*(F\triangle G)$. Consequently,
$$
m_\tau(F\triangle G)\leq m_\tau(F)+m_\tau(G).
$$
Replacing $G$ by $F\triangle G$ in this inequality gives
$$
m_\tau(G)\leq m_\tau(F)+m_\tau(F\triangle G).
$$
By symmetry, we conclude that
$$
|m_\tau(F)-m_\tau(G)|\leq m_\tau(F\triangle G)
\leq\frac12|F\triangle G|,
$$
where the last inequality follows by pairing consecutive endpoints
of $F\triangle G$. This yields \eqref{eq:lipschitz}.
\end{proof}

For a single interval $F$ of length $\ell$, the right derivative of
$m_\tau(F)=\min\{\ell/2,\tau\}$ with respect to $\tau$ is
$\mathbf1_{\{\tau<\ell/2\}}$.
Integrating this derivative over the lines parallel to $u$ and
dividing by $\omega_{n-1}$ gives \eqref{eq:N-ball} for $B_1$.
We use the same prescription for sections with several components.

Since $E$ is bounded and has polyhedral boundary, we may write
\[
\partial E = \bigcup_i S_i ,
\]
where the $S_i$ are finitely many closed $(n-1)$-dimensional convex
polytopes with pairwise disjoint relative interiors.
Indeed, by compactness, $\partial E$ is contained in the union
of finitely many affine hyperplanes, and the assertion follows
by subdividing these hyperplanes along their mutual intersections.
Let $\nu_i$ denote the constant exterior unit normal to $E$
on the relative interior of $S_i$. By \cite[Example~12.6]{m12},
\[
P(E) = \mathcal H^{n-1}(\partial E)
= \sum_i \mathcal H^{n-1}(S_i) ,
\qquad
\nu_E = \nu_i \quad \text{$\mathcal H^{n-1}$-a.e. on $S_i$}.
\]
We refer to the $S_i$ as the \emph{faces} of $E$.
If $u\cdot\nu_i\ne0$, every line parallel to $u$ meets $S_i$
in at most one point. If $u\cdot\nu_i=0$, then $S_i$ contains
a nontrivial line segment parallel to $u$.
Thus $u$ is regular for $E$ if and only if
\begin{align}\label{eq:regular}
u\cdot\nu_i\ne0\qquad\text{for every }i.
\end{align}
Fix such a direction and let $\Pi_u$ be the orthogonal projection
onto $u^\perp$. For any $y_i\in S_i$, the hyperplane containing $S_i$
is the graph in direction $u$ of
$$
f_i(x):=\frac{(y_i-x)\cdot\nu_i}{u\cdot\nu_i},\qquad x\in u^\perp.
$$
For each $x\in u^\perp$, every point of $\partial E_{u,x}$ is of
the form $f_i(x)$ for some $i$ with $x\in\Pi_u(S_i)$. Hence $E_{u,x}$
is a finite union of bounded intervals even when the line meets an
edge. With $E$ and $u$ fixed, we write
$$
m_\tau(x):=m_\tau(E_{u,x}),\qquad
k(x):=\frac12\#\partial^*(E_{u,x}).
$$
We write $\nabla m_\tau$ for the gradient with respect to $x\in u^\perp$ and
$\dot m_\tau$ for the right derivative in $\tau$.

If $v\in E_{u,x}\triangle E_{u,y}$, then the segment $[x+vu,y+vu]$
meets $\partial E$ and hence some $S_i$ at a point $z+vu$ with
$z\in[x,y]$. Since $f_i$ is affine on all of $u^\perp$, the value
$v=f_i(z)$ lies between $f_i(x)$ and $f_i(y)$, even if neither
$x$ nor $y$ belongs to $\Pi_u(S_i)$. Thus the intervals with
endpoints $f_i(x)$ and $f_i(y)$, as $i$ varies, cover
$E_{u,x}\triangle E_{u,y}$. Taking lengths and using
\eqref{eq:lipschitz}, we obtain
\begin{align}\label{eq:lipx}
|m_\tau(x)-m_\tau(y)|
\leq\frac{1}{2}\sum_i|f_i(x)-f_i(y)|
\leq\frac{|x-y|}{2}\sum_i|\nabla f_i|.
\end{align}
For fixed $x$ and all sufficiently small $\tau\in (0,\infty)$, every pair of
distinct endpoints costs $\tau$ in \eqref{eq:minimum}. Thus
$m_\tau(x)=k(x)\tau$ for such $\tau$. Since $m_\tau(x)$ is nondecreasing
and concave in $\tau$ and each face meets the line at most once,
$$
0\leq\dot m_z(x)\leq\dot m_0(x)=k(x)
\leq\frac12\sum_i\mathbf1_{\Pi_u(S_i)}(x),\qquad z\in [0,\infty).
$$
The last sum is bounded and compactly supported. By \eqref{eq:lipx},
$m_z(x)$ is therefore jointly Lipschitz in $(x,z)$. Its right derivative
in $z$ is measurable as a limit of difference quotients, and
$m_\tau(x)=\int_0^\tau\dot m_z(x)\,dz$. For $z\in [0,\infty)$ we define
\begin{align}\label{eq:N}
N_u(z):=\frac{1}{\omega_{n-1}}\int_{u^\perp}\dot m_z(x)\,dx.
\end{align}

\begin{proof}[Proof of Proposition \ref{prop:moment}]
For fixed $x$, the right derivative $\dot m_z(x)$ is nonincreasing and right continuous.
It vanishes for $2z>\operatorname{diam}E$ by the proof of
\eqref{eq:etabound}. Hence $N_u$ is bounded, nonnegative, nonincreasing,
right continuous and compactly supported, by dominated convergence.
By Tonelli's theorem,
\begin{align}\label{eq:cumulative}
\int_0^\tau N_u(z)\,dz=\frac{1}{\omega_{n-1}}\int_{u^\perp}m_\tau(x)\,dx.
\end{align}
Letting $\tau\to\infty$ and using \eqref{eq:etabound} and monotone
convergence, we obtain \eqref{eq:mass}. Setting $h=2\tau$ in
\eqref{eq:direction} and applying \eqref{eq:etabound}, we find
\begin{align*}
\frac{s(1-s)}{2^{1-s}\omega_{n-1}}J_u(E)
&=\frac{s(1-s)}{2\omega_{n-1}}\int_0^\infty\frac{1}{\tau^{1+s}}
\int_{u^\perp}\eta_{E_{u,x}}(2\tau)\,dx\,d\tau\notag\\
&\leq\frac{s(1-s)}{\omega_{n-1}}\int_0^\infty\frac{1}{\tau^{1+s}}
\int_{u^\perp}m_\tau(x)\,dx\,d\tau.
\end{align*}
By \eqref{eq:cumulative} and Tonelli's theorem,
\begin{align*}
\frac{s(1-s)}{2^{1-s}\omega_{n-1}}J_u(E)
&\leq s(1-s)\int_0^\infty\frac{1}{\tau^{1+s}}\int_0^\tau N_u(z)\,dz\,d\tau
=M_s(N_u).
\end{align*}
Dividing by $H$ and using \eqref{eq:momentH} and \eqref{eq:ball}
gives \eqref{eq:moment}. 

The assertions for $E=B_1$ were all proved above.
\end{proof}


\subsection{A Boundary Estimate for the Distribution of Sections}\label{sec:classical}

The functions $N_u$, defined in \eqref{eq:N}, continue to play a central role. In the previous subsection, we related the fractional perimeter of $E$ to the functions $N_u$ via \eqref{eq:polar} and \eqref{eq:moment}. Our goal in this subsection is to relate
these same functions to the classical perimeter of $E$. The connection comes from the fact that $N_u$ is constructed from the endpoints of the sections $E_{u,x}$, which correspond
to points on $\partial E$.

For the rest of this section, when $n=2$ we interpret
$v^{(n-2)/(n-1)}$ as $\mathbf1_{(0,\infty)}(v)$ for $v\in [0,\infty)$.

The following is the main result of this subsection.

\begin{proposition}\label{prop:boundary}
Let $E\subset\mathbb R^n$ be a bounded polyhedral set of positive
measure and let $u\in\mathbb S^{n-1}$ be a regular direction for $E$.
Then, for any $\tau\in (0,\infty)$ and any $\lambda,\mu\in [0,\infty)$, the function $N_u$
defined by \eqref{eq:N} satisfies
\begin{align}\label{eq:boundary}
&(n-1)\,\lambda\int_0^\tau N_u(z)^{\frac{n-2}{n-1}}\,dz+\mu N_u(\tau)\notag\\
&\quad\leq\frac{1}{2\omega_{n-1}}\int_{\partial E}
\max\left\{\lambda R(|\nu_E(y)\cdot u|),\mu|\nu_E(y)\cdot u|\right\}
\,d\mathcal H^{n-1}(y).
\end{align}
For $E=B_1$ and $\tau=t\in (0,1)$, the estimate holds with $N_{B_1}$
in place of $N_u$ for every $u\in\mathbb S^{n-1}$. Equality holds if and only if
\begin{align}\label{eq:switch}
\lambda R(t)=\mu t,
\end{align}
and in this case,
\begin{align}\label{eq:ball-bound}
&\frac{1}{2\omega_{n-1}}\int_{\mathbb S^{n-1}}
\max\{\lambda R(|y\cdot u|),\mu|y\cdot u|\}\,d\sigma(y)\notag\\
&\qquad=(n-1)\,\lambda\int_0^t R(v)^{n-2}\,dv+\mu R(t)^{n-1}.
\end{align}
\end{proposition}

Two features of \eqref{eq:boundary} will be important for us.
First, for fixed $\lambda$ and $\mu$, integration of the
right-hand side over all directions $u\in\mathbb S^{n-1}$ gives a multiple of
$P(E)$. Second, the right-hand side is independent of $\tau$.
Thus we are free to choose $\tau$ depending on $u$ without
affecting the result of this integration.

To see why the first term on the left-hand side of
\eqref{eq:boundary} is useful, take $\lambda=0$ and $\mu=1$.
We then obtain the same upper bound for $N_u(\tau)$ for all
$\tau>0$. Since $N_u$ is nonincreasing and right continuous,
this amounts to an upper bound on $N_u(0)$.

Even among nonnegative nonincreasing functions, the value at
zero and the integral alone do not suffice to obtain an upper
bound on $M_s(N)$ that is sharp for the ball. Indeed,
$G=\mathbf1_{[0,M)}$ has the same value at zero and the same
integral as $N_{B_1}$, but
$$
M_s(G)=M^{1-s}>H=M_s(N_{B_1})
$$
by strict concavity of $v\mapsto v^{1-s}$ and \eqref{eq:averages}.

Recall that the contribution of each pair of endpoints to
$m_\tau(x)$ is the smaller of $\tau$ and half the distance
between them. While the former varies with $\tau$, the latter
can vary as $x$ moves in $u^\perp$. This suggests estimating
the two derivatives of $m_\tau(x)$ simultaneously. The right
derivative with respect to $\tau$ gives rise to $N_u(\tau)$
by \eqref{eq:N}, while the gradient with respect to $x$ leads,
via the coarea formula and the isoperimetric inequality in
$u^\perp$, to the integral on the left-hand side of
\eqref{eq:boundary}.

To see how this integral arises, consider the unit ball $B_1$. For $x\in u^\perp$ with $|x|<1$,
the chord through $x$ parallel to $u$ has half-length $R(|x|)$,
so $m_\tau(x)=\min\{R(|x|),\tau\}$.
For $z\in (0,\min\{1,\tau\})$, the set $\{m_\tau>z\}$ is an $(n-1)$-dimensional
ball of radius $R(z)$. Its perimeter is
$$
(n-1)\omega_{n-1} R(z)^{n-2}=(n-1)\omega_{n-1} N_{B_1}(z)^{(n-2)/(n-1)}.
$$
This suggests the following lower bound for the variation of
$m_\tau$ for a general polyhedral set.

\begin{lemma}\label{lem:coarea}
Let $E\subset\mathbb R^n$ be a bounded polyhedral set of positive
measure and let $u\in\mathbb S^{n-1}$ be a regular direction for $E$.
Then, for any $\tau\in (0,\infty)$,
\begin{align}\label{eq:coarea}
\int_{u^\perp}|\nabla m_\tau(x)|\,dx
\geq (n-1)\omega_{n-1}\int_0^\tau N_u(z)^{\frac{n-2}{n-1}}\,dz.
\end{align}
\end{lemma}

\begin{proof}
We fix $\tau\in (0,\infty)$ and apply the coarea formula to $m_\tau$ and the isoperimetric inequality
in $u^\perp$ to its superlevel sets
(see \cite[Theorems 13.1 and 14.1]{m12}). Writing
$U(z):=|\{x\in u^\perp:m_\tau(x)>z\}|/\omega_{n-1}$, we obtain
\begin{align}\label{eq:coareaU}
\int_{u^\perp}|\nabla m_\tau(x)|\,dx
&=\int_0^\infty P(\{x\in u^\perp:\ m_\tau(x)>z\})\,dz\notag\\
&\geq (n-1)\omega_{n-1}\int_0^\infty U(z)^{\frac{n-2}{n-1}}\,dz,
\end{align}
where $P$ denotes the distributional perimeter in $u^\perp$.
In particular, when $n=2$, the isoperimetric inequality reduces to
$P(F)\geq2$ for any measurable set $F\subset\mathbb{R}$ of positive finite measure.

Set $V(z):=\mathbf1_{(0,\tau)}(z)N_u(z)$ for $z\in (0,\infty)$. If each nonempty
section is an interval, then $U=V$.
For a general section $m_\tau(x)$ may exceed $\tau$. We compare the
integrals of $U$ and $V$ over initial intervals instead. For any $a\in (0,\infty)$,
\eqref{eq:truncate} and \eqref{eq:cumulative} give
\begin{align*}
\int_0^a U(z)\,dz
&=\frac{1}{\omega_{n-1}}\int_{u^\perp}\min\{a,m_\tau(x)\}\,dx\\
&\leq\frac{1}{\omega_{n-1}}\int_{u^\perp}m_{\min\{a,\tau\}}(x)\,dx
=\int_0^a V(z)\,dz.
\end{align*}
Moreover, by \eqref{eq:cumulative},
$$
\int_0^\infty U(z)\,dz
=\frac{1}{\omega_{n-1}}\int_{u^\perp}m_\tau(x)\,dx
=\int_0^\infty V(z)\,dz.
$$
Consequently,
$$
\int_a^\infty U(z)\,dz\geq\int_a^\infty V(z)\,dz
\qquad\text{for all }a\geq0.
$$

We now use a standard majorization argument.
For $r>0$, let $a:=|\{z>0:U(z)>r\}|$. Using first the
monotonicity of $U$ and then the preceding inequality, we obtain
\begin{align*}
	\int_0^\infty\min\{U(z),r\}\,dz
	&=ra+\int_a^\infty U(z)\,dz\\
	&\geq ra+\int_a^\infty V(z)\,dz\\
	&\geq\int_0^\infty\min\{V(z),r\}\,dz.
\end{align*}
For $n\geq3$, put $q=(n-2)/(n-1)$. Multiplying this inequality
by $q(1-q)r^{q-2}$ and integrating over $r\in(0,\infty)$,
we use Tonelli's theorem and the identity
$$
w^q=q(1-q)\int_0^\infty\min\{w,r\}r^{q-2}\,dr,
\qquad w\geq0.
$$
For $n=2$, we divide the same inequality by $r$ and let
$r\downarrow0$, using monotone convergence and the fact that
$\min\{w,r\}/r\to\mathbf1_{(0,\infty)}(w)$.
In either case, we obtain
\begin{align}\label{eq:powerUV}
	\int_0^\infty U(z)^{\frac{n-2}{n-1}}\,dz
	\geq\int_0^\infty V(z)^{\frac{n-2}{n-1}}\,dz
	=\int_0^\tau N_u(z)^{\frac{n-2}{n-1}}\,dz.
\end{align}
Combining \eqref{eq:coareaU} and \eqref{eq:powerUV} proves
\eqref{eq:coarea}.
\end{proof}

\begin{proof}[Proof of Proposition \ref{prop:boundary}]
	Fix a direction $u\in\mathbb S^{n-1}$ that is regular for $E$ and let
	$\tau\in (0,\infty)$ and $\lambda,\mu\in [0,\infty)$.
	By Lemma \ref{lem:coarea} and \eqref{eq:N}, we have
\begin{align}\label{eq:both}
&(n-1)\,\lambda\int_0^\tau N_u(z)^{(n-2)/(n-1)}\,dz+\mu N_u(\tau)\notag\\
&\qquad\leq\frac1{\omega_{n-1}}\int_{u^\perp}
\left[\lambda|\nabla m_\tau(x)|+\mu\dot m_\tau(x)\right]\,dx.
\end{align}
We emphasize that the key point is to estimate the two derivatives in the integrand
simultaneously, so that each endpoint of the section is counted
only once.

The relative boundaries of the faces have dimension at most
$n-2$, so their projections onto $u^\perp$ have measure zero.
Fix $x\in u^\perp$ outside these projections. The line
$x+\mathbb R u$ crosses each face it meets in its relative
interior. The heights of these intersections are precisely
the jump points of $\mathbf1_{E_{u,x}}$. Since $\Pi_u$ is
an affine isomorphism from the hyperplane containing $S_i$ onto
$u^\perp$, membership in $\Pi_u(S_i)$ is constant near $x$.
The heights $f_i(x)$ of the faces met by $x+\mathbb R u$ are distinct
because the relative interiors of the faces are disjoint. Their order
persists near $x$. Thus, with $k=k(x)$,
for all $y$ near $x$ we have
$$
E_{u,y}=\bigcup_{j=1}^k(v_{2j-1}(y),v_{2j}(y)),\qquad
v_1(y)<\cdots<v_{2k}(y),
$$
where the $v_j$ are the affine functions $f_i$ for which
$x\in\Pi_u(S_i)$, arranged in increasing order. If $k=0$, the
section is empty throughout this neighborhood.

By \eqref{eq:lipx} and Rademacher's theorem \cite[Theorem 7.8]{m12}, we may also assume that
$m_\tau$ is differentiable at $x$. Identify each endpoint $v_i(x)$
with its index $i$. Choose a pairing $\pi$ of $\{1,\ldots,2k\}$ and
a subset $\pi'\subseteq\pi$ attaining the minimum in \eqref{eq:affine}
at $(x,\tau)$. Write
$$
L(y,z):=\frac{1}{2}\sum_{(i,j)\in\pi'}[v_j(y)-v_i(y)]+(k-\#\pi')z,
\quad i<j\ \text{in each pair}.
$$
For $y$ near $x$ and all $z\geq0$, we have $m_z(y)\leq L(y,z)$,
with equality at $(x,\tau)$. This holds for every choice of
$\pi$ and $\pi'$ attaining the minimum in \eqref{eq:affine}
at $(x,\tau)$. The function $y\mapsto L(y,\tau)-m_\tau(y)$
is differentiable at $x$ and has a local minimum there, so
its gradient vanishes at $x$. Likewise, the function
$z\mapsto L(x,z)-m_z(x)$ has a minimum at $\tau$, so its
right derivative there is nonnegative. Consequently,
\begin{align*}
\nabla m_\tau(x)
=\nabla_y L(x,\tau)
=\frac12\sum_{(i,j)\in\pi'}(\nabla v_j-\nabla v_i)
\end{align*}
and
\begin{align*}
\dot m_\tau(x)\leq\partial_z L(x,\tau)=k-\#\pi'.
\end{align*}
It follows that
\begin{align}\label{eq:graphcost}
\lambda|\nabla m_\tau(x)|+\mu\dot m_\tau(x)
&\leq\frac{\lambda}{2}\sum_{(i,j)\in\pi'}
\bigl(|\nabla v_i|+|\nabla v_j|\bigr)+\mu(k-\#\pi')\notag\\
&\leq\frac12\sum_{j=1}^{2k}\max\{\lambda|\nabla v_j|,\mu\}\notag\\
&=\frac12\sum_i\mathbf1_{\Pi_u(S_i)}(x)
\max\{\lambda|\nabla f_i|,\mu\}.
\end{align}
In the second inequality, each endpoint of a pair in $\pi\setminus\pi'$
accounts for $\mu/2$. The last equality follows by indexing the endpoints by
the faces they lie on. Since
$$
|\Pi_u(S_i)|=|\nu_i\cdot u|\,\mathcal H^{n-1}(S_i),\qquad
|\nabla f_i|=\frac{R(|\nu_i\cdot u|)}{|\nu_i\cdot u|},
$$
the integral of the last member of \eqref{eq:graphcost} is
\begin{align*}
&\frac12\sum_i
\max\{\lambda R(|\nu_i\cdot u|),\mu|\nu_i\cdot u|\}\,\mathcal H^{n-1}(S_i)\\
&\quad=\frac12\int_{\partial E}
\max\{\lambda R(|\nu_E(y)\cdot u|),\mu|\nu_E(y)\cdot u|\}\,d\mathcal H^{n-1}(y).
\end{align*}
Substitution into \eqref{eq:both} proves \eqref{eq:boundary}.

We now consider the unit ball.
For $y\in\partial B_1$, the number $v=|y\cdot u|$ is the half-length
of the chord through $y$ parallel to $u$. The contribution of this
chord to $m_t$ is $\min\{v,t\}$, which suggests splitting the boundary
integral at $v=t$. For every continuous $f$ on $[0,1]$, integration
over the sphere \cite[Corollary A.5]{abr01} gives
\begin{align}\label{eq:latitude}
\frac{1}{2\omega_{n-1}}\int_{\mathbb S^{n-1}}f(|y\cdot u|)\,d\sigma(y)
=(n-1)\int_0^1 f(v)R(v)^{n-3}\,dv.
\end{align}
For $n=2$ the density $1/R(v)$ is integrable. Applying
\eqref{eq:latitude} to $f(v)=\max\{\lambda R(v),\mu v\}$ and using
the first term on $(0,t)$ and the second on $(t,1)$, we find that
the left-hand side of \eqref{eq:ball-bound} is at least
$$
(n-1)\,\lambda\int_0^t R(v)^{n-2}\,dv
+(n-1)\,\mu\int_t^1 vR(v)^{n-3}\,dv
=(n-1)\,\lambda\int_0^t R(v)^{n-2}\,dv+\mu R(t)^{n-1}.
$$
This proves \eqref{eq:boundary} for $E=B_1$ and $\tau=t$, since
$\nu_{B_1}(y)=y$ and $N_{B_1}(v)=R(v)^{n-1}$ for $v\in (0,1)$.
If \eqref{eq:switch} holds, the monotonicity of $v/R(v)$ on $(0,1)$
gives $\lambda R(v)\geq\mu v$ for $v\in [0,t]$ and the reverse inequality
for $v\in [t,1]$. Thus we have equality.
Conversely, if $\lambda R(t)\ne\mu t$, the larger of the two terms
in the maximum stays the same on a neighborhood of $t$. The split
at $t$ then strictly underestimates the integral in \eqref{eq:ball-bound}.
\end{proof}


\subsection{A One-Dimensional Comparison Inequality}\label{sec:one}

In this subsection, we use the family of estimates \eqref{eq:boundary} to bound $M_s(N_u)$ in \eqref{eq:moment} when $|E|=\omega_n$.
For each $t\in(0,1)$, we shall choose $\lambda(t)$ and $\mu(t)$,
independently of $u$, so as to have equality in
\eqref{eq:boundary} for the ball at $\tau=t$. For $E$, however, we shall apply the estimate at a value
of $\tau$ that depends on both $t$ and $N_u$. Our task is to choose $\lambda$, $\mu$
and $\tau$ in such a way that integration over $t$ yields the
desired bound on $M_s(N_u)$.

The resulting one-dimensional inequality will be proved for
a more general class of functions $N$ that includes the
functions $N_u$.

Let $N:[0,\infty)\to[0,\infty)$ be bounded and nonincreasing, with
bounded support and the same mass as $N_{B_1}$, that is,
\begin{align}\label{eq:assume}
\int_0^\infty N(z)\,dz=M=\int_0^1 R(t)^{n-1}\,dt.
\end{align}
Put $T:=\sup\{z\in [0,\infty):N(z)>0\}$. For $t\in [0,1]$ let
$Z(t)\in [0,T]$ be the unique number satisfying
\begin{align}\label{eq:transport}
\int_0^{Z(t)}N(z)\,dz=\int_0^t R(v)^{n-1}\,dv.
\end{align}
For a fixed pair of nonnegative integrable functions $\lambda,\mu$
on $(0,1)$, set
\begin{align}\label{eq:functional}
I(N):=\int_0^1\left[
(n-1)\,\lambda(t)\int_0^{Z(t)}N(z)^{(n-2)/(n-1)}\,dz+\mu(t)N(Z(t))\right]dt.
\end{align}
We note that for $N=N_{B_1}$ we have $Z(t)=t$.

\begin{proposition}\label{prop:one}
Let $s\in (0,1)$.
Then there are nonnegative integrable functions $\lambda,\mu$ on $(0,1)$
and a constant $\alpha_{n,s}\in (0,\infty)$, all depending only on $n$ and $s$,
such that
\begin{align}\label{eq:calibration}
\lambda(t)R(t)=t\mu(t)\quad(t\in (0,1)),\qquad
I(N_{B_1})=c_{n,s}H.
\end{align}
Moreover, for any $b\in [1,\infty)$ and any bounded nonincreasing function
$N:[0,\infty)\to[0,\infty)$ with bounded support and
$\int_0^\infty N(z)\,dz=M$,
\begin{align}\label{eq:one}
b^{1-s}M_s(N)-[s+(1-s)b]H+\alpha_{n,s}H(\sqrt b-1)^2
\leq I(N)-I(N_{B_1}).
\end{align}
For $b=1$, equality holds if and only if $N(z)=N_{B_1}(z)$ for all $z\in (0,\infty)$.
\end{proposition}

In particular, taking $b=1$ gives
$$
M_s(N)-M_s(N_{B_1})
\leq I(N)-I(N_{B_1}).
$$
Thus $N_{B_1}$ minimizes the functional $I-M_s$ among all
functions $N$ satisfying the assumptions of
Proposition \ref{prop:one}. To prove Theorem \ref{thm:normalized},
we need the full family \eqref{eq:one} with a remainder
independent of $N$.

Since $N>0$ on $[0,T)$, both integrals in \eqref{eq:transport}
are continuous and strictly increasing as functions of their
respective upper limits. Thus $Z$ is an increasing homeomorphism
of $[0,1]$ onto $[0,T]$. For any $y\in[0,1]$ and any nonnegative
Borel function $f$ on $[0,T]$, we have
$$
\int_0^y f(Z(t))R(t)^{n-1}\,dt
=\int_0^{Z(y)} f(z)N(z)\,dz.
$$
Indeed, for $f=\mathbf1_{[0,Z(a)]}$ with $a\in[0,1]$, this is
\eqref{eq:transport} with $t=\min\{a,y\}$. Since $Z$ is onto,
the general case follows by uniqueness of finite Borel measures.

Taking $f(z)=1/N(z)$ for $z<T$ and $f(T)=0$, and writing
\begin{align}\label{eq:derivative}
X(t):=\frac{R(t)^{n-1}}{N(Z(t))}>0,\qquad t\in (0,1),
\end{align}
we obtain
\begin{align}\label{eq:ac}
Z(y)=\int_0^y X(t)\,dt,\quad y\in [0,1],\qquad
\int_0^1 X(t)\,dt=T.
\end{align}
In particular, $Z$ is absolutely continuous on $[0,1]$ and
$Z'=X$ almost everywhere.

The change of variables $z=Z(y)$ gives
\begin{align}\label{eq:changetwo}
M_s(N)
&=\int_0^1 (1-s)R(y)^{n-1}Z(y)^{-s}\,dy\notag\\
&=\int_0^1 (1-s)y^{-s}R(y)^{n-1}
\left[\frac1y\int_0^y X(t)\,dt\right]^{-s}\,dy.
\end{align}
For $t\in (0,1)$, set
\begin{align}\label{eq:W}
W(t):=\frac{1}{R(t)^{n-1}}\int_t^1 (1-s)y^{-s-1}R(y)^{n-1}\,dy.
\end{align}
For $y\in (0,1)$, \eqref{eq:derivative} gives
$X(t)\geq R(y)^{n-1}/N(0)>0$ for every $t\in (0,y)$.
Since $X$ is integrable by \eqref{eq:ac} and $r\mapsto r^{-s}$ is
convex on $(0,\infty)$, Jensen's inequality yields
\begin{align*}
\left[\frac{1}{y}\int_0^y X(t)\,dt\right]^{-s}
\leq\frac{1}{y}\int_0^y X(t)^{-s}\,dt.
\end{align*}
Substituting this estimate into \eqref{eq:changetwo} and applying
Tonelli's theorem, we obtain
\begin{align}\label{eq:weighted}
M_s(N)
&\leq\int_0^1 (1-s)y^{-s-1}R(y)^{n-1}\int_0^y X(t)^{-s}\,dt\,dy\notag\\
&=\int_0^1 R(t)^{n-1}W(t)X(t)^{-s}\,dt.
\end{align}

To express $I(N)$ in terms of $X$, we change variables
$z=Z(v)$ and use \eqref{eq:derivative} to obtain
\begin{align*}
\int_0^{Z(t)} N(z)^{\frac{n-2}{n-1}}\,dz
=\int_0^t R(v)^{n-2}X(v)^{\frac{1}{n-1}}\,dv.
\end{align*}
For $n=2$ both sides equal $Z(t)$, since $N>0$ on $(0,T)$.
For $t\in (0,1)$, set
$$
A(t):=\frac{1}{R(t)}\int_t^1\lambda(v)\,dv.
$$
Substitution into \eqref{eq:functional} and Tonelli's theorem give
\begin{align}\label{eq:I}
I(N)
&=(n-1)\int_0^1R(v)^{n-2}X(v)^{1/(n-1)}\int_v^1\lambda(t)\,dt\,dv
+\int_0^1 R(t)^{n-1}\frac{\mu(t)}{X(t)}\,dt\notag\\
&=\int_0^1R(t)^{n-1}\left[(n-1)\,A(t)X(t)^{1/(n-1)}+\frac{\mu(t)}{X(t)}\right]\,dt.
\end{align}

To motivate the choice of $\lambda$ and $\mu$, take $b=1$ in
\eqref{eq:one} and compare the integrands in \eqref{eq:I} and
\eqref{eq:weighted} pointwise. We want
$$
x\mapsto(n-1)\,A(t)x^{1/(n-1)}+\frac{\mu(t)}{x}-W(t)x^{-s},\qquad x\in (0,\infty),
$$
to be minimal at $x=1$, the value for the ball. In addition, equality
for the ball in \eqref{eq:boundary} requires $\lambda(t)R(t)=t\mu(t)$
by \eqref{eq:switch}. The first-order condition at $x=1$ and the
definition of $A$ then lead to
\begin{align}\label{eq:system}
\mu(t)-A(t)=sW(t),\qquad
R(t)A(t)=\int_t^1\frac{v\mu(v)}{R(v)}\,dv.
\end{align}
Differentiating the second equation and using the first, we obtain
$$
A'(t)=-\frac{st}{R(t)^2}W(t)
=\frac{1}{n-1}\big[(1-s)(t^{-s}-1)-sW(t)\big]',
$$
where the last equality follows from \eqref{eq:W}.
Since $W(1^-)=0$, this determines $A$ up to an additive
constant $\beta=A(1^-)\geq0$. Adding $\beta$ to $A$ adds
$\beta$ to $\mu$ by \eqref{eq:system} and hence $n\beta M$
to $I(N_{B_1})$ by \eqref{eq:I}, since $X=1$ for the ball.
We therefore take $\beta=0$.

\begin{lemma}\label{lem:weights}
Let $s\in (0,1)$ and let $W$ be defined
by \eqref{eq:W}. For $t\in (0,1)$, set
\begin{align}\label{eq:weights}
A(t):=\frac{(1-s)(t^{-s}-1)-sW(t)}{n-1},\quad
\mu(t):=A(t)+sW(t),\quad
\lambda(t):=\frac{t\mu(t)}{R(t)}.
\end{align}
Then \eqref{eq:system} holds, $A\in L^\infty(0,1)$,
$\lambda,\mu\in L^1(0,1)$, and
\begin{align}\label{eq:bounds}
0<A(t)<\mu(t)\leq (1-s)(t^{-s}-1).
\end{align}
Moreover,
\begin{align}\label{eq:identities}
\int_0^1 R(t)^{n-1}W(t)\,dt=H,\qquad
\int_0^1 R(t)^{n-1}\,A(t)\,dt=\frac{1-s}{n-1}(H-M),
\end{align}
and
\begin{align}\label{eq:weight-int}
\int_0^1 R(t)^{n-1}[(n-1)\,A(t)+\mu(t)]\,dt=c_{n,s}H,
\end{align}
where $M$ and $H$ are given by \eqref{eq:moments} and \eqref{eq:momentH}.
\end{lemma}

\begin{proof}
By \eqref{eq:W} and the strict decrease of $R$,
$$
0<sW(t)<s(1-s)\int_t^1 y^{-s-1}\,dy=(1-s)(t^{-s}-1),\qquad t\in (0,1).
$$
Hence $A>0$, and \eqref{eq:bounds}
follows from $\mu=A+sW=(1-s)(t^{-s}-1)-(n-2)A$. In particular $\mu$ is
integrable and $A(1^-)=0$. Since $R'=-t/R$, \eqref{eq:W} gives
$W'(t)=(n-1)\,tW(t)/R(t)^2-(1-s)t^{-s-1}$. Hence, by \eqref{eq:weights},
\begin{align*}
-A'(t)=\frac{st}{R(t)^2}W(t),\qquad
-[R(t)A(t)]'=\frac{t}{R(t)}[A(t)+sW(t)]=\lambda(t).
\end{align*}
The first derivative satisfies
$$
0<-A'(t)\leq (1-s)\frac{t(t^{-s}-1)}{1-t^2}.
$$
The upper bound is $O(t^{1-s})$ at zero and tends to $s(1-s)/2$ at one.
Thus $A$ is bounded. Integrating the second identity from $t$ to $1$
proves \eqref{eq:system} and gives $\int_0^1\lambda=A(0^+)<\infty$.

Finally, by \eqref{eq:W}, Tonelli's theorem and \eqref{eq:weights},
\begin{align*}
\int_0^1 R(t)^{n-1}W(t)\,dt
=\int_0^1 (1-s)y^{-s-1}R(y)^{n-1}\int_0^y dt\,dy=H
\end{align*}
and
\begin{align*}
(n-1)\int_0^1R(t)^{n-1} A(t)\,dt
=H-(1-s)M-sH=(1-s)(H-M).
\end{align*}
Substituting $\mu=A+sW$ now gives
\begin{align*}
\int_0^1 R(t)^{n-1}[(n-1)\,A(t)+\mu(t)]\,dt
&=n\frac{1-s}{n-1}(H-M)+sH=c_{n,s}H.
\end{align*}
\end{proof}

\begin{proof}[Proof of Proposition \ref{prop:one}]
Let $\lambda$ and $\mu$ be as in Lemma \ref{lem:weights}. The first identity in
\eqref{eq:calibration} follows from \eqref{eq:weights}. For the ball
we have $X=1$, so the second follows from \eqref{eq:I} and
\eqref{eq:weight-int}.

We first check that the integrals in \eqref{eq:I} and \eqref{eq:weighted}
are finite. Suppressing the argument $t$, we have $X^{1/(n-1)}\leq 1+X$
and $R^{n-1}\mu/X=N(Z)\mu\leq N(0)\mu$ by \eqref{eq:derivative}. Thus
\eqref{eq:I} is finite by \eqref{eq:ac} and Lemma \ref{lem:weights}.
Since $X^{-s}\leq 1-s+s/X$ and $sW\leq\mu$, \eqref{eq:identities} gives
\begin{align*}
\int_0^1 R^{n-1}WX^{-s}\,dt
\leq (1-s)H+\int_0^1 R^{n-1}\frac{\mu}{X}\,dt<\infty.
\end{align*}
Using \eqref{eq:I} and $\mu=A+sW$, we obtain
\begin{align*}
I(N)-I(N_{B_1})
&=\int_0^1 R^{n-1}\left[(n-1)\,A(X^{1/(n-1)}-1)+\mu(X^{-1}-1)\right]\,dt\\
&=\int_0^1 R^{n-1}\left[A((n-1)\,X^{1/(n-1)}+X^{-1}-n)+sW(X^{-1}-1)\right]\,dt.
\end{align*}
Combining the last term with the estimate \eqref{eq:weighted}
and using $H=\int_0^1 R^{n-1}W\,dt$ from \eqref{eq:identities}, we find
\begin{align}\label{eq:remainder}
&I(N)-I(N_{B_1})+[s+(1-s)b]H-b^{1-s}M_s(N)\notag\\
&\quad\geq\int_0^1 R^{n-1}\left\{
A((n-1)\,X^{1/(n-1)}+X^{-1}-n)+W[(1-s)b+sX^{-1}-b^{1-s}X^{-s}]\right\}\,dt.
\end{align}

The term multiplying $A$ vanishes at $X=1$, and that multiplying
$W$ vanishes at $X=1/b$.
To estimate their sum from below, put $v:=X^{-1}$ and $\theta:=\min\{s,1-s\}$.
By the arithmetic-geometric mean inequality, we have
$$
(n-1)v^{-1/(n-1)}+2\sqrt v\geq n+1,
$$
or, equivalently,
$$
(n-1)v^{-1/(n-1)}+v-n\geq(\sqrt v-1)^2.
$$
Similarly, since $1-s-\theta$, $s-\theta$ and $2\theta$
are nonnegative and sum to one, the arithmetic-geometric
mean inequality gives
$$
(1-s-\theta)b+(s-\theta)v+2\theta\sqrt{bv}
\geq b^{1-s-\theta}v^{s-\theta}(bv)^\theta
=b^{1-s}v^s.
$$
Rearranging, we obtain the refined Young inequality
(see also \cite[(2.1)]{km10})
$$
(1-s)b+sv-b^{1-s}v^s\geq\theta(\sqrt v-\sqrt b)^2.
$$

Completing the square yields
\begin{align*}
&A(\sqrt v-1)^2+\theta W(\sqrt v-\sqrt b)^2\\
&\quad=(A+\theta W)\left(\sqrt v-\frac{A+\theta W\sqrt b}{A+\theta W}\right)^2
+\frac{\theta AW}{A+\theta W}(\sqrt b-1)^2.
\end{align*}
Combining these estimates with \eqref{eq:remainder} proves
\eqref{eq:one} with
\begin{align*}
\alpha_{n,s}:=\frac{1}{H}\int_0^1 R(t)^{n-1}
\frac{\theta A(t)W(t)}{A(t)+\theta W(t)}\,dt.
\end{align*}
Since $0<\theta AW/(A+\theta W)\leq A$ on $(0,1)$, this constant is positive
and finite.

For $b=1$, equality in \eqref{eq:one} forces
$\int_0^1 R^{n-1}(A+\theta W)(X^{-1/2}-1)^2\,dt=0$. Thus $X=1$ almost
everywhere. By \eqref{eq:ac} and \eqref{eq:derivative},
$$
Z(t)=t\quad(t\in [0,1]),\qquad T=1,\qquad
N(t)=R(t)^{n-1}\quad\text{for a.e. }t\in (0,1).
$$
Monotonicity of $N$ and continuity of $R$ give the pointwise identity
on $(0,1)$ and $0\leq N(1)\leq\lim_{t\to1^-}R(t)^{n-1}=0$.
Conversely, if $N(z)=N_{B_1}(z)$ for $z\in (0,\infty)$, then $Z(t)=t$,
$M_s(N)=H$ and both sides of \eqref{eq:one} vanish for $b=1$.
\end{proof}


\subsection{Proof of Theorem \ref{thm:normalized}}\label{sec:average}

\begin{proof}
	Fix $b\in [1,\infty)$. The functions $\lambda,\mu$ and the constant $\alpha_{n,s}$
in Proposition \ref{prop:one} depend only on $n$ and $s$. We first prove
\eqref{eq:family} for a bounded polyhedral set $E$ with $|E|=\omega_n$.

Let $u\in\mathbb S^{n-1}$ be a regular direction for $E$. By Proposition \ref{prop:moment},
the function $N_u$ defined by \eqref{eq:N} satisfies
\eqref{eq:assume}. Let $Z$ be the map in \eqref{eq:transport} for
$N=N_u$. In the integral defining $I(N_u)$, we apply
Proposition \ref{prop:boundary} for each $t\in (0,1)$ with
$\tau=Z(t)>0$ and with $\lambda(t)$ and $\mu(t)$ in place of
$\lambda$ and $\mu$, respectively. Here $Z(t)$ depends on $u$,
whereas $\lambda(t)$ and $\mu(t)$ are independent of $u$. Put
\begin{align*}
K(\tau):=\int_0^1\max\{\lambda(t)R(\tau),\mu(t)\tau\}\,dt,\qquad \tau\in [0,1].
\end{align*}
The function $K$ is continuous by dominated convergence, since the
integrand is bounded by $\lambda(t)+\mu(t)$. The three estimates
\eqref{eq:moment}, \eqref{eq:one} and
\eqref{eq:boundary}, in this order, give
\begin{align}\label{eq:fixed}
&H\left[b^{1-s}\frac{J_u(E)}{J_u(B_1)}-s-(1-s)b+\alpha_{n,s}(\sqrt b-1)^2\right]\notag\\
&\quad\leq b^{1-s}M_s(N_u)-[s+(1-s)b]H+\alpha_{n,s}H(\sqrt b-1)^2\notag\\
&\quad\leq I(N_u)-I(N_{B_1})\notag\\
&\quad\leq\frac{1}{2\omega_{n-1}}\int_{\partial E}
 K(|\nu_E(y)\cdot u|)\,d\mathcal H^{n-1}(y)-c_{n,s}H.
\end{align}
In the last step we used Tonelli's theorem and
$I(N_{B_1})=c_{n,s}H$ from \eqref{eq:calibration}.

For every $\nu\in\mathbb S^{n-1}$, the relation
$\lambda(t)R(t)=t\mu(t)$ allows us to use the equality case of
Proposition \ref{prop:boundary} for the ball. By Tonelli's theorem
and \eqref{eq:ball-bound},
\begin{align}\label{eq:angle}
&\frac{1}{2\omega_{n-1}}\int_{\mathbb S^{n-1}}
 K(|\nu\cdot u|)\,d\sigma(u)\notag\\
&\quad=\int_0^1\left[(n-1)\,\lambda(t)\int_0^t R(v)^{n-2}\,dv
 +\mu(t)R(t)^{n-1}\right]dt
 =I(N_{B_1})=c_{n,s}H.
\end{align}
The exceptional directions form a finite union of great subspheres
of surface measure zero. We average only the first and last members
of \eqref{eq:fixed} over $u$. The first is measurable by the continuity
of translations in $L^1$, and the last is continuous since $K$ is
continuous and $P(E)<\infty$. By \eqref{eq:avg-delta-s} and
\eqref{eq:angle}, we obtain
\begin{align*}
H\left\{b^{1-s}[1+\delta_s(E)]-s-(1-s)b+\alpha_{n,s}(\sqrt b-1)^2\right\}
\leq c_{n,s}H\left[\frac{P(E)}{n\omega_n}-1\right]
=c_{n,s}H\delta(E).
\end{align*}
Since $H>0$, this proves \eqref{eq:family} when $|E|=\omega_n$.

For $|E|\in (0,\infty)$, let $r_E:=(|E|/\omega_n)^{1/n}$ be the radius
of $E^\ast$. If $E$ is a bounded polyhedral set, we apply the estimate
just proved to $r_E^{-1}E$. Since both deficits $\delta(E)$ and $\delta_s(E)$ are invariant under
dilations, \eqref{eq:family} follows for $E$.

Let $|E|\in (0,\infty)$ and $P(E)<\infty$. By the polyhedral approximation theorem \cite[Theorem 13.8 and Remark 13.13]{m12}, there is a sequence of bounded open sets \(E_j\) with polyhedral boundary such that
\[
|E_j\triangle E|\longrightarrow0,\qquad P(E_j)\longrightarrow P(E).
\]
Passing to a subsequence, we may assume that $\mathbf1_{E_j}\to\mathbf1_E$
almost everywhere. Since $r_{E_j}\to r_E>0$, we may discard finitely
many terms to ensure $|E_j|>0$. Then $\delta(E_j)\to\delta(E)$
and $P_s(E_j^\ast)\to P_s(E^\ast)>0$. Since
$\mathbf1_{E_j}(x)[1-\mathbf1_{E_j}(y)]\to
\mathbf1_E(x)[1-\mathbf1_E(y)]$ for almost every $(x,y)$,
Fatou's lemma gives
\begin{align*}
1+\delta_s(E)
=\frac{P_s(E)}{P_s(E^\ast)}
\leq\liminf_{j\to\infty}\frac{P_s(E_j)}{P_s(E_j^\ast)}
=\liminf_{j\to\infty}[1+\delta_s(E_j)].
\end{align*}
Since $b$ is fixed and $\alpha_{n,s}$ is independent of $j$,
applying \eqref{eq:family} to $E_j$ and passing to the lower limit
gives \eqref{eq:family} for $E$.
\end{proof}

\begin{remark}[On the optimal coefficients]\label{rem:optimal}
Fix $s\in (0,1)$. What are the smallest constants that can
replace $c_{n,s}$ in the
linear bound $\delta_s(E)\leq c_{n,s}\delta(E)$ and in the nonlinear
bound in \eqref{eq:deficit}? These are two distinct questions.
The optimal coefficients are, respectively,
$$
C_{\mathrm{lin}}:=\sup_{\delta(E)>0}\frac{\delta_s(E)}{\delta(E)}
\quad\text{and}\quad
C_{\mathrm{nl}}:=\sup_{\delta(E)>0}
\frac{s\big[(1+\delta_s(E))^{1/s}-1\big]}{\delta(E)},
$$
where the suprema are taken over all measurable sets $E\subset\mathbb R^n$
with $|E|\in (0,\infty)$, $P(E)<\infty$ and $\delta(E)>0$.
The example of two equal balls whose distance tends to infinity gives
$$
C_{\mathrm{lin}}\geq\frac{2^{s/n}-1}{2^{1/n}-1},
\qquad C_{\mathrm{nl}}\geq s.
$$
Thus we may restrict both suprema to sets with $\delta_s(E)>0$.

The remainder in \eqref{eq:nonlinear-remainder} relates the two
optimal coefficients. In fact,
$$
C_{\mathrm{lin}}\leq C_{\mathrm{nl}}
\leq \frac{c_{n,s}+\alpha_{n,s}C_{\mathrm{lin}}}{1+\alpha_{n,s}}
\leq c_{n,s}.
$$
The first inequality follows from concavity of $t\mapsto t^s$ and
the last from Theorem \ref{thm:deficit}. To prove the middle one,
set $b=(1+\delta_s(E))^{1/s}$. Since
$2\sqrt b\leq b^s+b^{1-s}\leq b^s+s+(1-s)b$, we have
$$
s(b-1)-\delta_s(E)=sb+1-s-b^s\leq(\sqrt b-1)^2.
$$
Multiplying by $\alpha_{n,s}$ and adding \eqref{eq:nonlinear-remainder}
gives
$$
(1+\alpha_{n,s})s(b-1)\leq c_{n,s}\delta(E)+\alpha_{n,s}\delta_s(E).
$$
Dividing by $\delta(E)$ and taking the supremum proves the claim.

In particular, $C_{\mathrm{lin}}=c_{n,s}$ if and only if
$C_{\mathrm{nl}}=c_{n,s}$. Since the same comparison holds for the
individual quotients, if either quotient tends to $c_{n,s}$ along a
sequence of sets, then so does the other. Such a sequence necessarily
satisfies $\delta(E)\to0$. Indeed, dividing
\eqref{eq:nonlinear-remainder} by $b-1$ gives
$$
0\leq\alpha_{n,s}\frac{\sqrt b-1}{\sqrt b+1}
\leq\frac{c_{n,s}\delta(E)}{b-1}-s\longrightarrow0.
$$
Thus $b\to1$ and, since $s(b-1)/\delta(E)\to c_{n,s}>0$,
also $\delta(E)\to0$.

For fixed $n$, the lower bounds above and the estimate $c_{n,s}=O(s)$
as $s\to0^+$ show that both optimal coefficients are of order $s$.
To verify the latter estimate, note that for $s\in (0,1/2]$
and $w\in (0,1]$,
$$
0\leq w^{1-s}-w
=\int_0^s w^{1-v}|\log w|\,dv
\leq s\sqrt{w}\,|\log w|
\leq\frac{2s}{e}.
$$
Taking $w=R(|x|)$ and averaging over the unit ball in
$\mathbb R^{n-1}$ gives $0<H-M\leq 2s/e$ by \eqref{eq:averages}.
Hence \eqref{eq:c-moments} yields
$$
s<c_{n,s}=s+\frac{n(1-s)}{n-1}\frac{H-M}{H}
\leq \left(1+\frac{2n}{e(n-1)M}\right)s.
$$

The first coefficient has a variational interpretation. The fractional
perimeter used by Mellet and Wu \cite[Theorem 2.4(i)]{mw21} is twice
ours. In our normalization, their theorem states that for $a\in (0,\infty)$ the
unit ball minimizes
$$
P(E)-2as(1-s)P_s(E)
$$
among sets of finite perimeter and volume $\omega_n$ if and only if
$a\omega_n^{(1-s)/n}\leq\gamma_1^*(n,s)$, where $\gamma_1^*(n,s)$
is their threshold for global minimality. This minimality is equivalent to
$$
2as(1-s)P_s(B_1)\delta_s(E)\leq P(B_1)\delta(E)
$$
for every set $E$ of volume $\omega_n$ and finite perimeter.
Since both deficits are invariant under dilations, we obtain
$$
\sup_{\delta(E)>0}\frac{\delta_s(E)}{\delta(E)}
=\frac{P(B_1)\omega_n^{(1-s)/n}}
{2s(1-s)P_s(B_1)\gamma_1^*(n,s)}.
$$
\end{remark}

\smallskip

\noindent\textbf{Acknowledgements}\quad
The authors acknowledge the use of AI tools.
All mathematical arguments and proofs in the
final manuscript were independently verified and finalized by
the authors, who take full responsibility for their correctness.

\bigskip

\noindent Rupert L. Frank

\smallskip

\noindent Mathematisches Institut, Ludwig-Maximilians Universit\"at M\"unchen,
Theresienstr. 39,
80333 M\"unchen, Germany;
Munich Center for Quantum
Science and Technology,
Schellingstr. 4, 80799 M\"unchen, Germany

\smallskip

\noindent {\it E-mail}: \texttt{r.frank@lmu.de}

\bigskip

\noindent Paata Ivanisvili

\smallskip

\noindent Department of Mathematics, University of California, Irvine,
510C Rowland Hall, Irvine, CA 92697-3875, USA

\smallskip

\noindent {\it E-mail}: \texttt{pivanisv@uci.edu}

\bigskip

\noindent
Xiaosheng Lin

\smallskip

\noindent
School of Science, Jimei University,
Xiamen 361021, The People's Republic of China

\smallskip

\noindent {\it E-mail}: \texttt{xslin@jmu.edu.cn}

\bigskip

\noindent Dachun Yang, Wen Yuan and Yangyang Zhang

\smallskip

\noindent Laboratory of Mathematics and Complex Systems
(Ministry of Education of China),
School of Mathematical Sciences, Institute for Advanced Study,
Beijing Normal University,
Beijing 100875, The People's Republic of China

\smallskip

\noindent{\it E-mails:} \texttt{dcyang@bnu.edu.cn} (D. Yang)

\noindent\phantom{{\it E-mails:}} \texttt{wenyuan@bnu.edu.cn} (W. Yuan)

\noindent\phantom{{\it E-mails:}} \texttt{yangyzhang@bnu.edu.cn} (Y. Zhang)

\bigskip

\noindent Sibei Yang

\medskip

\noindent School of Mathematics and Statistics, Lanzhou University, Lanzhou 730000, The People's Republic of China

\smallskip

\noindent{\it E-mail:} \texttt{yangsb@lzu.edu.cn}

\end{document}